\documentclass[12pt]{amsart}
\usepackage[all]{xy}
\usepackage{graphicx}
\usepackage{tikz}

\usepackage{amsmath}
\usepackage{amssymb}
\usepackage{amsfonts}
\usepackage{mathrsfs}
\usepackage{mathtools}

\newcommand{\Cdb}{\ensuremath{\mathbb{C}}}
\newcommand{\Ddb}{\ensuremath{\mathbb{D}}}

\newcommand{\Rdb}{\ensuremath{\mathbb{R}}}

\newcommand{\Tdb}{\ensuremath{\mathbb{T}}}

\newcommand{\C}{\mbox{${\mathcal C}$}}

\renewcommand{\P}{\mbox{${\mathcal P}$}}

\newcommand{\X}{\mbox{${\mathcal X}$}}

\newcommand{\norm}[1]{\Vert#1\Vert}
\newcommand{\bignorm}[1]{\bigl\Vert#1\bigr\Vert}

\newtheorem{theorem}{Theorem}[section]
\newtheorem{lemma}[theorem]{Lemma}
\newtheorem{corollary}[theorem]{Corollary}
\newtheorem{proposition}[theorem]{Proposition}

\theoremstyle{remark}
\newtheorem{remark}[theorem]{\bf Remark}
\theoremstyle{definition}

\numberwithin{equation}{section}

\begin{document}

\title[Similarity properties of compact operators]
{Similarity properties and polygonal functional calculus for 
commuting compact operators}

\author[C. Le Merdy]{Christian Le Merdy}
\email{clemerdy@univ-fcomte.fr}
\address{Université de Franche-Comté, CNRS, LmB, F-25000 Besançon, France}

\author[M. N. Reshmi ]{M.N. Reshmi}
\email{mazhavanreshmi@gmail.com}
\address{Institute de Math\'ematiques Toulouse,
Universit\'e  Paul Sabatier, 118, route de Narbonne
F-31062 Toulouse Cedex 9, FRANCE}

\date{\today}

\begin{abstract} 
Let $X$ be a Banach space, let $1<p<\infty$ and let $(T_1,\ldots,T_d)$ be a 
commuting family of power bounded compact
operators on $X$. On the one hand,
 we prove the existence 
of a Banach space $Y$ which is a quotient of a subspace of a Bochner
space $L^p(\X;X)$ and of an isomorphism 
$S\colon Y\to X$ such that 
$\norm{S^{-1}T_kS}\leq 1$ for all $k=1,\ldots,d$.
On the other hand,
we prove that there exist an open convex polygon 
$\Delta\subset\Ddb$ and a constant $K\geq 1$ such that 
$\norm{\varphi(T_1,\ldots,T_d)}\leq K\sup\{\vert\varphi(z_1,\ldots,z_d)\vert\, :\, 
(z_1,\ldots,z_d)\in\Delta^d\}$ for all polynomial $\varphi$ in $d$ variables. 
These results are already new in the Hilbert space setting.
\end{abstract}

\maketitle

\noindent
{\it 2000 Mathematics Subject Classification :}  
47A60, 47A13, 47B07.

\noindent
{\it Key words:} 
Functional calculus, similarity, compact operators.

\vskip 1cm

\section{Introduction}\label{1Intro} 

Similarity problems form a classical and important area of operator theory. In the Hilbert space 
setting in particular, the question of determining which operators are similar to a contraction 
emerged in the 1950s  from a series of 
papers of Sz.-Nagy.
Among the early results established at that time are the following two notable theorems. 
On the one hand, a power bounded operator $T \in B(H)$ on a Hilbert space $H$ is 
not necessarily similar to a contraction, and is not even necessarily polynomially bounded \cite{Fo, H}. 
On the other hand, if $T$ is compact and power bounded, then it is similar to a 
contraction \cite{SN}. Halmos's problem, stated following these early works as
``Is every polynomially bounded operator similar to a contraction?" in \cite{H}, was solved 
much later by Pisier, see \cite[Chapter 9]{P4}.

Subsequently, 
Pisier \cite{P2} established the existence of two commuting operators $T_1, T_2 \in B(H)$ 
that are similar to a contraction without being so simultaneously. Specifically, 
the existence of invertible operators $S_1, S_2 \in B(H)$ such that $\norm{S_1^{-1}T_1S_1}\leq 1$
 and $\norm{S_2^{-1}T_2S_2}\leq 1$ does not imply the existence of an invertible operator 
$S\in B(H)$ such that $\norm{S^{-1}T_1S}\leq 1$ and $\norm{S^{-1}T_2S}\leq 1$.

In this note, we show that if $(T_1,\dots,T_d)$ is a commuting $d$-tuple of power bounded compact 
operators on $H$, then there exists an invertible operator $S \in B(H)$ such that
$\norm{S^{-1}T_kS} \leq 1$ for all $k=1,\ldots,d$.
This simultaneous similarity property seems to have been overlooked until now. 
It was only in 2019 that the finite-dimensional case was treated by 
Clou\^{a}tre-Mbacke \cite{CM}.

In fact, we establish a version of the result above in a Banach space setting. 
Let $X$ be any Banach space and let $(T_1,\dots,T_d)$ 
be a commuting $d$-tuple of power bounded compact 
operators on $X$. For any $1<p<\infty$, we prove the existence 
of a Banach space $Y$ which is a quotient of a subspace of a Bochner
space $L^p(\X;X)$ and of an isomorphism 
$S\colon Y\to X$ such that $\norm{S^{-1}T_kS}\leq 1$ for all $k=1,\ldots,d$.

Similarity problems are often closely related to functional calculus questions, 
as can be seen for example in \cite{P4} (see also \cite{AFL, ArLM1, LMRMN}). 
This is the case for the study 
of commuting $d$-tuples of compact operators that we carry out here.
Let $\Ddb=\{z\in\Cdb\, :\, \vert z\vert<1\}$ be the open unit disc. We show 
that if  $(T_1,\dots,T_d)$ 
is a commuting $d$-tuple of power bounded compact 
operators on some Banach space $X$,
then  there exist a open convex polygon
$\Delta\subset \Ddb$ and a constant $K\geq 1$ such that
\begin{equation}\label{Polygonal}
\norm{\varphi(T_1,\ldots, T_d)} 
\leq K \sup\bigl\{\vert\varphi(z_1,\ldots,z_d)\vert\,:\, 
(z_1,\ldots,z_d)\in\Delta^d\bigr\},
\end{equation}
for all polynomial $\varphi$ in $d$ variables. 

This implies that $(T_1,\dots,T_d)$
is polynomially bounded, that is, it satisfies
an estimate $\norm{\varphi(T_1,\ldots, T_d)}
\lesssim \sup_{{\mathbb D}^d}\vert\varphi\vert\,$.
Note that even when $X=H$ is a Hilbert space, 
such an estimate, which can be regarded as a generalized von Neumann inequality,
is not known for general $d$-tuples of commuting contractions 
(see \cite{GS, HW} for more on this problem).

To obtain the functional calculus and similarity results mentioned above, 
we use the notion of a Ritt$_E$ operator and the functional calculus naturally 
associated with it. This topic was introduced in \cite{BLM} and developed notably in 
\cite{B, LMRMN, LMRMN2, MPR}. 
A simple but crucial observation is that every compact operator is a Ritt$_E$ 
operator for some $E$,
see Lemma \ref{6Compact}.

Section 2 contains the necessary preliminary results concerning Ritt$_E$ 
operators. Section 3 revisits the finite-dimensional case treated in \cite{CM}. 
Section 4 establishes the main results announced above. In the latter, it will prove convenient 
to treat compact operators together with Rota operators, namely operators with spectral radius $<1$.

\section{Ritt$_E$ operators and their functional calculus }\label{2RittE} 
Let $d\geq 1$ be an integer. 
For any Banach space $Z$, for any non empty set $\Omega\subset \Cdb^d$ and for any
bounded function $\varphi\colon \Omega\to Z$, we set 
$$
\norm{\varphi}_{\infty,\Omega} = \sup\bigl\{\norm{\varphi(z)}_Z\, :\, z\in\Omega\bigr\}.
$$
We let $\P$ denote the algebra of all complex polynomials in one variable, and let 
$\P_d$ denote the algebra of all complex polynomials in $d$ variables. We will use the 
natural identification
$\P_d=\P\otimes\cdots\otimes\P$, where this tensor product has $d$ factors.

Let $X$ be a complex Banach space and let $B(X)$ denote the Banach
algebra of all bounded operators $T\colon X\to X$. We let $\sigma(T)$ denote the spectrum of $T\in B(X)$ 
and for any $z\in \Cdb\setminus\sigma(T)$, we let $R(z,T) = (z-T)^{-1}$ denote the
resolvent operator of $T$ at $z$.

We say that $T\in B(X)$ is power bounded if there exists a constant $C_0\geq 1$ such 
that 
$$
\norm{T^n}\leq C_0,\qquad n\geq 0.
$$

Let $\Tdb=\{z\in\Cdb\, :\, \vert z\vert =1 \}$ 
denote the unit circle. Throughout this
section we fix a finite (non empty) subset 
$$
E=\{\xi_1,\ldots,\xi_N\}\subset \Tdb.
$$
and we assume here that the points 
$\xi_j$ are pairwise distinct.

Let $T\in B(X)$. We say that $T$ is a Ritt$_E$ 
operator if $\sigma(T)\subset\overline{\Ddb}$ and
there exists a constant $C\geq 0$ such that
$$
\norm{R(z,T)}\leq C\max\biggl\{\frac{1}{\vert \xi_j -z\vert}\,\, :\, j=1,\ldots,N\biggr\},\qquad
z\in \Cdb\setminus\overline{\Ddb}.
$$
This notion was introduced in \cite{BLM}
and constitutes a natural generalization of the notion of a Ritt operator (for which we refer to \cite{LM-Book}).

\begin{figure}[!h]
    \includegraphics[scale=0.25]{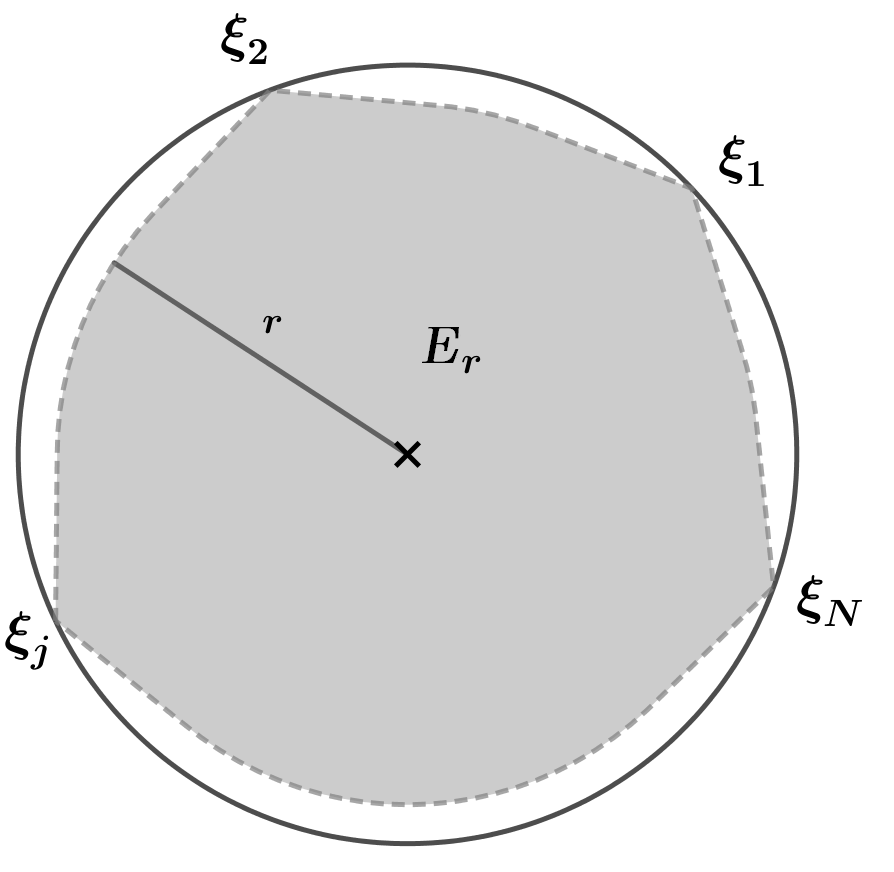}
    \caption{The domain $E_r$}
    \label{fig:stolz}
\end{figure}

For any $r\in(0,1)$, we let $D(0,r)=\{z\in\Cdb\, :\, \vert z\vert<r\}$. Then we let
$E_r$ be the interior of the convex hull of $D(0,r)$ and $E$, see Figure \ref{fig:stolz}. According to
\cite[Lemma 2.8]{BLM}, for any Ritt$_E$ operator $T\in B(X)$, there exists 
$r\in(0,1)$ such that $\sigma(T)\subset\overline{E_r}$.

Let $(T_1,\ldots,T_d)$ be a commuting 
$d$-tuple of Ritt$_E$ operators on $X$.
In \cite[Definition 2.2]{LMRMN2}, given 
any $r_1,\ldots,r_d\in(0,1)$,
we defined 
the bounded $H^\infty(E_{r_1}\times\cdots\times 
E_{r_d})$-functional calculus property for $(T_1,\ldots,T_d)$.
In the present paper, we 
say that $(T_1,\ldots,T_d)$ 
admits a bounded $H^\infty_E$-functional calculus if 
it admits a bounded $H^\infty(E_{r_1}\times\cdots\times 
E_{r_d})$-functional calculus property
for some $r_1,\ldots,r_d\in(0,1)$. The next result follows from \cite[Theorem 2.10]{BLM}
and \cite[Lemma 2.3]{LMRMN2}.

\begin{lemma}\label{H-Infty}
Let  $(T_1,\ldots,T_d)$ be a commuting
$d$-tuple of operators on $X$. The following assertions are equivalent.
\begin{itemize}
\item [(i)] Each 
$T_k$ is a Ritt$_E$ operator and $(T_1,\ldots,T_d)$
admits a bounded $H^\infty_E$-functional 
calculus.
\item  [(ii)] There exist $r\in(0,1)$ and a constant 
$K\geq 1$ such that 
$$
\norm{\varphi(T_1,\ldots,T_d)}\leq K\norm{\varphi}_{\infty, E_r^d},
\qquad\varphi\in \P_d.
$$
\end{itemize}
\end{lemma}

Property (ii), which relies solely on the 
action of polynomials on $(T_1,\ldots,T_d)$, 
can obviously be taken as the definition of the 
bounded $H^\infty_E$-functional calculus. It 
has the advantage of being immediately comparable 
to other simple definitions relating to functional 
calculus. In particular, 
we recall that $(T_1,\ldots,T_d)$ is called
polynomially bounded if there exists a constant 
$K\geq 1$ such that 
$$
\norm{\varphi(T_1,\ldots,T_d)}\leq K\norm{\varphi}_{\infty, {\mathbb D}^d},
\qquad\varphi\in \P_d.
$$
Then it is plain that a bounded $H^\infty_E$-functional calculus implies polynomial boundedness.

In the same vein, we say that 
$(T_1,\ldots,T_d)$ admits a bounded 
polygonal functional calculus
if there exist an open convex polygon 
$\Delta\subset\Ddb$
and a constant $K\geq 1$ such that 
$$
\norm{\varphi(T_1,\ldots,T_d)}\leq K\norm{\varphi}_{\infty, \Delta^d},
\qquad\varphi\in \P_d.
$$
When $d=1$, this notion was formally introduced in \cite[Section 3]{BLM}
but the idea underlying this definition 
actually goes back to de Laubenfels 
\cite{dL} who proved (with a different wording) 
that if $T$ 
is a Ritt$_E$ operator on Hilbert space and 
$T$ is polynomially bounded, then
$T$ admits a bounded polygonal functional calculus.

For any $r\in(0,1)$ and $E$ as above, 
there exists an open convex polygon 
$\Delta\subset\Ddb$
containing $E_r$. Conversely, for any such 
$\Delta\subset\Ddb$, there exist a finite
$E\subset \Tdb$ and $r\in(0,1)$ such that 
$\Delta\subset E_r$. Therefore, 
by Lemma \ref{H-Infty},
$(T_1,\ldots,T_d)$ admits a bounded 
polygonal functional calculus
if and only if there exist 
a finite $E\subset\Tdb$ such that 
$(T_1,\ldots,T_d)$ 
admits a bounded $H^\infty_E$-functional calculus. 
Indeed, the notion of polygonal functional 
calculus is convenient when dealing 
with $H^\infty_E$-functional calculus with 
sets $E$ that may vary.

For the sake of clarity, we note that if
$(T_1,\ldots,T_d)$ 
admits a bounded $H^\infty_E$-functional calculus,
then each $T_k$ admits a bounded $H^\infty_E$-functional calculus, but the converse may be false
\cite[Remark 5.2]{LMRMN2}.

Let  $1<p<\infty$. 
For any $\sigma$-finite measure space $(\X,\mu)$,
we let $L^p(\X;X)$
denote the Bochner space of all measurable functions $\phi\colon\X\to X$ 
(defined up to almost everywhere zero functions) such that the norm function
 $t\mapsto\norm{\phi(t)}_X$ belongs to $L^p(\X)$. 
This is a Banach space for the norm $\norm{\phi}_{L^p({\mathcal X};X)} = 
\norm{\norm{\phi(\,\cdotp)}_X}_{L^p({\mathcal X})}$, see e.g. 
\cite[Chapters I-IV]{DU}.

We will need the following dilation property. 
We refer e.g. to \cite[Appendix A]{LM-Book} for the auxiliary
notion of finite cotype.

\begin{theorem}\label{Mondal}
Let $X$ be a reflexive Banach space such that both $X$ and $X^*$ have finite cotype. 
Let $d\geq 1$ be an integer and
let $(T_1,\ldots,T_d)$ be a commuting $d$-tuple of Ritt$_E$-operators on $X$. Let $1<p<\infty$.
 If each $T_k$ has a bounded
$H^\infty_E$-functional calculus, then  there
exist a $\sigma$-finite measure space $(\X,\mu)$, a commuting $d$-tuple $(U_1,\ldots,U_d)$ 
of isometric isomorphisms on
$L^p(\X;X)$, and  two bounded operators $J\colon X\to L^p(\X;X)$ and  $Q \colon  L^p(\X;X)\to X$
such that
$$
T_1^{n_1}\cdots T_d^{n_d} = Q U_1^{n_1}\cdots U_d^{n_d}J,\qquad
n_1,\ldots,n_d\geq 0.
$$
\end{theorem}

This result is stated for $d=2$ in \cite[Theorem 1.2]{MPR}. Its proof extends 
easily to any positive integer $d$.

We note that Theorem \ref{Mondal} will be used in the case when the $d$-tuple
$(T_1,\ldots,T_d)$ admits a bounded
$H^\infty_E$-functional calculus.  Under this stronger assumption, the conclusion also follows
from the proof of   \cite[Theorem 1.2]{LMRMN2}.

We let $SQ^p(X)$ denote the class of Banach spaces isometrically 
isomorphic to a quotient of a subspace of a Bochner space $L^p(\X;X)$, that is, spaces
of the form $Z_1/Z_2$, where $Z_2\subset Z_1\subset L^p(\X;X)$ for some measure space $(\X,\mu)$.
Denote $SQ^p$ for $SQ^p(\Cdb)$. Then if $X$ is an $L^p$-space (or even an $SQ^p$-space),
$SQ^p(X)$-spaces coincide with $SQ^p$-spaces. Furthermore, $SQ^2$-spaces coincide with Hilbert spaces.

 Applying Theorem \ref{Mondal} and  \cite[Proposition 2.4]{AFL} with $\mathscr{S} =  {\mathbb N}_0^d$,
we obtain the following similarity property.

\begin{corollary}\label{SimSim}
Let $X$ be a reflexive Banach space such that both  $X$ and $X^*$ have
finite cotype. Let  $(T_1,\ldots, T_d)$ be a commuting $d$-tuples of 
Ritt$_E$ operators on $X$, such that each $T_k$ has a bounded
$H^\infty_E$-functional calculus.
Then for any $1<p<\infty$,  there exists an $SQ^p(X)$-space $Y$ and
an isomorphism $S\colon Y\to X$ such that $\norm{S^{-1} T_kS}\leq 1$ for all $k=1,\ldots,d$.
\end{corollary}

\section{Finite dimensional case}\label{3FD} 
We let $\overset{\vee}{\otimes}$ and $\overset{\wedge}{\otimes}$ denote the injective and the projective Banach space tensor
products, respectively. See e.g. \cite[Chapter VIII]{DU} or \cite{Ryan}
for basic information on these tensor products.

We let $A(\Ddb)\subset C(\Tdb)$ denote the disc algebra, which is the closure of $\P$ in $C(\Tdb)$.
It follows e.g. from \cite[Section 3.2]{Ryan} that
\begin{equation}\label{A}
A(\Ddb)\overset{\vee}{\otimes}\cdots\overset{\vee}{\otimes}A(\Ddb)\,\subset
C({\mathbb T}^d)\qquad\hbox{isometrically},
\end{equation}
where the left handside is the injective tensor product of $d$ copies of the disc algebra.

The following is essentially \cite[Theorem 4.2]{CM}, see also Remark \ref{Clouatre2}. 
We provide a short proof.
We will use the elementary fact that on finite dimensional spaces, power bounded operators
are automatically poynomially bounded. 

\begin{proposition}\label{Clouatre1}
Let $X$ be a finite dimensional Banach space, let $d\geq 1$ be an integer
and let $(T_1,\ldots,T_d)$ be a commuting family of power bounded operators
on $X$. Then $(T_1,\ldots,T_d)$ is polynomially bounded.
\end{proposition}

\begin{proof}
For every $k=1,\ldots, d$, $T_k$ is polynomially bounded hence $\varphi\in\P\mapsto \varphi(T_k)$
extends to a bounded homorphism $u_k\colon A(\Ddb)\to B(X)$. Then,
$u_1\otimes\cdots\otimes u_d$ extends to a bounded map
$$
u\colon A(\Ddb)\overset{\vee}{\otimes}\cdots\overset{\vee}{\otimes}A(\Ddb)\longrightarrow 
B(X)\overset{\vee}{\otimes}\cdots\overset{\vee}{\otimes} B(X).
$$
Since $X$ is finite dimensional, the above injective tensor product of $d$ copies of $B(X)$
is isomorphic to the corresponding projective tensor product, that is,
$$
B(X)\overset{\vee}{\otimes}\cdots\overset{\vee}{\otimes} B(X)\approx
B(X)\overset{\wedge}{\otimes}\cdots\overset{\wedge}{\otimes} B(X).
$$
Let $m\colon B(X)\otimes\cdots \otimes B(X)\to B(X)$ be the product map,
given by $m(R_1\otimes\cdots\otimes R_d)=R_1\cdots R_d$
for all $R_1,\ldots,R_d\in B(X)$.
Then $m$ extends to a contraction (still denoted by)
$$
m\colon B(X)\overset{\wedge}{\otimes}\cdots\overset{\wedge}{\otimes} B(X)\longrightarrow B(X).
$$
It follows from (\ref{A})  that the norm of any $\varphi\in\P_d$  in the injective tensor product of $d$ copies of
$A(\Ddb)$ is equal to $\norm{\varphi}_{\infty,{\mathbb T}^d}$, and hence to
$\norm{\varphi}_{\infty,{\mathbb D}^d}$.
Thus, we have an estimate
$$
\norm{m\circ u(\varphi)}_{B(X)}\lesssim \norm{\varphi}_{\infty,{\mathbb D}^d},\qquad \varphi\in\P_d.
$$
Now it is easy to check that $m\circ u(\varphi)=\varphi(T_1,\ldots,T_d)$. Therefore, the above estimate shows that
 $(T_1,\ldots,T_d)$ is polynomially bounded.
\end{proof}

\begin{remark}\label{Clouatre2}
We refer the reader to \cite[Chapters 3 $\&$ 4]{P4} for 
basics on completely bounded maps.
Let $X=H$ be a finite dimensional Hilbert space and let 
$T_1,\ldots,T_d$ as in Proposition \ref{Clouatre1}. Let $w:=m\circ u$ be the bounded map
given by the above proof.  Since $B(H)$ is finite dimensional,
$w$ is automatically completely bounded. Recall (\ref{A}) and note that the $d$-times injective tensor product
$A(\Ddb)\overset{\vee}{\otimes}\cdots\overset{\vee}{\otimes}A(\Ddb)$
is actually a  unital subalgebra of $C(\Tdb^d)$. Moreover,  $w$ is a  homomorphism. Hence Paulsen's theorem \cite[Theorem 4.3]{P4} ensures that there exists
an invertible $S\in B(H)$ such that $\norm{S^{-1}\varphi(T_1,\ldots,T_d)S}\leq \norm{\varphi}_{\infty,{\mathbb T}^d}$
for all $\varphi\in\P_d$. This implies \cite[Theorem 4.2]{CM}, which states the existence of $S$ as above such that
$\norm{S^{-1}T_kS}\leq 1$ for all $j=1,\ldots,d$.

Corollary \ref{Hilbert} and its proof (see below)
provide  another route to 
\cite[Theorem 4.2]{CM} without recourse to complete boundedness.
\end{remark}

We now consider Ritt$_E$ operators on finite dimensional spaces.

\begin{proposition}\label{Reduction}
Let $E\subset\Tdb$ be a non empty finite subset. 
Let $X$ be a finite dimensional Banach space, let $d\geq 1$ be an integer
and let $(T_1,\ldots,T_d)$ be a commuting family of Ritt$_E$ operators on $X$. 
If $(T_1,\ldots,T_d)$ is polynomially bounded, then it admits a bounded 
$H^\infty_E$-functional calculus.
\end{proposition}

\begin{proof}
We will use the notion of $R$-boundedness,
for which we refer, for example, to \cite[Appendix A]{LM-Book}.
We recall that boundedness and $R$-boundedness are
equivalent on finite dimensional spaces. Consequently, each $T_k$ 
is actually an $R$-Ritt$_E$ operator in the sense of \cite[Definition 3.7]{BLM} (see also \cite[Subsection 2.3]{LMRMN2}). 
Therefore, by applying the implication (iii)$\Rightarrow$(i) of  \cite[Theorem 1.2]{LMRMN2} with $Y=X$,
we obtain the desired result. 
\end{proof}

\section{Compact operators and Rota operators}\label{4Compact} 
Throughout this section, $X$ is an arbitrary 
Banach space.
Following classical terminology, we say that an 
operator $T\colon X\to X$
is a Rota operator if $\sigma(T)\subset\Ddb$. 
This is equivalent to $T^n\to 0$.
More precisely, if $r\in(0,1)$ is such that $\sigma(T)\subset D(0,r)$, 
then there exists a constant $C\geq 1$ such 
that 
$$
\norm{T^n}\leq C r^n,\qquad 
n\geq 0.
$$
It is clear that a Rota operator is a
Ritt$_E$ operator for any finite $E\subset\Tdb$.

Our objective is to prove the following theorem.

\begin{theorem}\label{Full-Main} 
Let $d\geq 1$ be an integer and let
$(T_1,\dots,T_d)$ be a commuting family of power bounded on $X$
such that each $T_k$ is either a compact or a Rota operator. 
\begin{itemize}
\item [(1)] The $d$-tuple $(T_1,\dots,T_d)$ admits a polygonal functional calculus.
\item [(2)] For any $1<p<\infty$, there exist an $SQ^p(X)$-space $Y$ and an isomorphism $S\colon Y\to X$ such that $\norm{S^{-1}T_kS}\leq 1$ 
for all $k=1,\ldots,d$.
\end{itemize}
\end{theorem}

We start with the easy case of Rota operators.

\begin{lemma}\label{6Rota}
Let 
$(T_1,\ldots,T_d)$ be a commuting $d$-tuple of
Rota operators on $X$.
\begin{itemize}
\item [(1)] For any finite $E\subset\Rdb$, 
$(T_1,\ldots,T_d)$ admits a bounded 
$H^\infty_E$-functional calculus.
\item [(2)] Property (2) of Theorem \ref{Full-Main} holds.
\end{itemize}
\end{lemma}

\begin{proof}
To prove (1), 
fix $r\in(0,1)$ such that $\sigma(T_k)\subset D(0,r)$ 
for every $k=1,\ldots,d$. Let
$\C_r = \partial D(0,r)$ be the circle or radius $r$, 
oriented counterclockwise.
For any
$\varphi\in \P_d$, we may write 
$$
\varphi(T_1,\ldots,T_d) =\Bigl(
\frac{1}{2\pi i}\Bigr)^d
\int_{{\mathcal C}_r^d}\varphi(z_1,\ldots,z_d) \prod_{k=1}^d R(z_k,T_k)\prod_{k=1}^d
dz_k.
$$
For every $k$,  the function
$z\mapsto R(z,T_k)$ is well defined and continuous,  
hence bounded on 
$\C_r$. Therefore,  we derive
\begin{align*}
\norm{\varphi(T_1,\ldots,T_d)} 
&\leq \prod_{k=1}^d \bignorm{R(\,\cdotp, T_k)}_{\infty,{\mathcal C}_r} \norm{\varphi}_{\infty,{\mathcal C}_r^d}\\
&\leq \prod_{k=1}^d \bignorm{R(\,\cdotp, T_k)}_{\infty,{\mathcal C}_r} \norm{\varphi}_{\infty,E_r^d}.
\end{align*}
This estimate shows that $(T_1,\ldots,T_d)$  admits a bounded 
$H^\infty_E$-functional calculus.

To prove (2), consider 
$$
Z= \ell^p_{{\mathbb N}_0^d}(X)
$$
and define $J\colon X\to Z$ by
$$
J(x) = \bigl(T_1^{n_1}T_2^{n_2}\cdots T_d^{n_d}(x)\bigr)_{n_1,\ldots,n_d\in{\mathbb N}_0}.
$$
For $r\in(0,1)$ close enough to $1$, there is a constant $C\geq 1$
such that $\norm{T_k^n}\leq Cr^{n}$ for all $n\geq 0$ and for every
$k=1,\ldots,n$. Therefore,
$$
\sum_{(n_1,\ldots,n_d)\in {\mathbb N}_0^d} 
\bignorm{T_1^{n_1}T_2^{n_2}\cdots T_d^{n_d}}^p\,\leq C^{dp} 
\Bigl(\sum_{n=0}^\infty r^{np}\Bigr)^d\,<\infty.
$$
This implies that $J$ is a well-defined bounded operator.
Using the $d$-tuple $(n_1,\ldots,n_d)=(0,\ldots,0)$, we see that
$\norm{J(x)}\geq \norm{x}$ for all $x\in X$. Therefore,
$J$ is 1-1 and $Y:={\rm Ran}(J)$ is closed. By construction,
$Y$ is an $SQ^p(X)$-space.

For every $k=1,\ldots,d$, define $U_k\colon Y\to Y$ by 
setting $U_k(J(x))=JT_k(x)$ for all $x\in X$. Then
$U_k$ is a contraction and $S^{-1} T_k S=U_k$, where 
$S\colon Y\to Y$ is the inverse of $J$ on its range. 
This proves the claimed similarity property.
\end{proof}

\begin{lemma}\label{6Compact}
Let $T$ be a power bounded compact operator on $X$.
Then there exists a finite set $E\subset \Tdb$
such that $T$ is a Ritt$_E$ operator
and $T$ admits a bounded 
$H^\infty_E$-functional calculus.
\end{lemma}

\begin{proof}
Let $T\in B(X)$ be a power bounded compact operator on some $X$.
By Lemma \ref{6Rota}, we may assume that $T$ is not a Rota operator.
Let $E=\sigma(T)\cap\Tdb$, then $E\not=\emptyset$.
Since $T$ is compact, the set $\sigma(T)\setminus\{0\}$ consists of isolated 
eigenvalues with algebraic finite multiplicity.
This implies that $E$ is finite. Moreover, using a spectral projection
from the Dunford-Riesz functional calculus of $T$, we may find a 
direct sum decomposition $X=V'\oplus V''$ into
two closed $T$-invariant subspaces of
$X$ such that $V'$ is finite dimensional
and the induced operators $T'=T_{\vert V'\to V'}$ and
$T''=T_{\vert V''\to V''}$ satisfy
$$
\sigma(T') = E
\qquad\hbox{and}\qquad
\sigma(T'') = \sigma(T)\setminus E.
$$

Let us write $E=\{\xi_1,\ldots,\xi_N\}$,
with distinct values $\xi_j$. Since $T$
is power bounded, $T'$ is diagonalizable, i.e.
$V'={\rm Ker}(\xi_1-T)\oplus\cdots \oplus {\rm Ker}(\xi_N-T)$.
This readily follows from the Jordan decomposition 
of $T'$.
This diagonal form implies the existence of $K\geq 1$
such that for all $\varphi\in \P$,
$$
\norm{\varphi(T')}\leq K\max\bigl\{\vert\varphi(\xi_1)\vert ,\ldots,
\vert\varphi(\xi_N)\vert\bigr\}.
$$
By Lemma \ref{H-Infty},
this shows that $T'$ is a Ritt$_E$ operator with a 
bounded $H^\infty_E$-functional calculus.

Further, by Lemma \ref{6Rota}, 
$T''$ also is a Ritt$_E$ operator
with a bounded 
$H^\infty_E$-functional calculus.
Therefore, 
$T=T'\oplus T''$ is a Ritt$_E$ operator with
a bounded $H^\infty_E$-functional calculus.
\end{proof}

\begin{proof}[Proof of  Theorem \ref{Full-Main}]
Since $T_2,\ldots, T_d$ commute with $T_1$, they commute with 
the spectral projections of $T_1$. Hence the
proof of the above lemma yields a
direct sum decomposition
$X=V'\oplus V''$ with the following properties: $V'$ is finite dimensional,
$V'$ and $V''$ are $T_k$-invariant for 
every $k=1,\ldots,d$,
and ${T_1}_{\vert V''\to V''}$ is a Rota operator. 
(Note that $V'=\{0\}$ if $T_1$ is a Rota operator.)

Applying a similar argument to the restriction 
${T_2}_{\vert V''\to V''}$, we find a new direct sum decomposition 
$V'' = W'\oplus W''$ such that 
$W'$ and $W''$ are $T_k$-invariant for every 
$k=1,\ldots,d$, $W'$ is finite dimensional 
and ${T_2}_{\vert W''\to W''}$ is a Rota operator. 
Thus, $X=(V'\oplus W')\oplus W''$
is a decomposition into $T_k$-invariant
subspaces, $k=1,\ldots,d$, such that $V'\oplus W'$ is finite
dimensional and 
${T_1}_{\vert W''\to W''}$ and ${T_2}_{\vert W''\to W''}$ 
are both Rota operators.
By induction, we finally obtain the existence of a direct sum decomposition
$$
X= X'\oplus X'',
$$
such that $X'$ and $X''$ are $T_k$-invariant for every $k=1,\ldots,d$,
$X'$ is finite dimensional and the restriction of $T_k$ to $X''$
is a Rota operator 
for every $k=1,\ldots,d$.

Let $T_{k}'$ and $T_{k}''$ denote the restrictions 
of $T_k$ to $X'$ and $X''$, respectively.
On the one hand,
Proposition \ref{Clouatre1} ensures that $(T_{1}',\ldots,T_{d}')$ is polynomially bounded.
By Lemma \ref{6Compact}, there exists a
finite set $E\subset \Tdb$  such that each
$T_{k}'$ is a Ritt$_E$ operator. 
It therefore follows from Proposition  
\ref{Reduction} that 
the $d$-tuple $(T_{1}',\ldots,T_{d}')$
admits a bounded $H_E^\infty$-functional calculus.
On the other hand, Lemma \ref{6Rota} ensures that 
the $d$-tuple $(T_{1}'',\ldots,T_{d}'')$
admits a bounded $H_E^\infty$-functional calculus.
Consequently, $(T_{1},\ldots,T_{d})$
admits a bounded $H_E^\infty$-functional calculus and part (1) follows.

To prove (2), let us consider the above decomposition $X=X'\oplus X''$, and
note that any $SQ^p(X')$-space or any $SQ^p(X'')$-space is automatically 
an $SQ^p(X)$-space.
On  the one hand, it follows from (1)
and from Corollary \ref{SimSim} that there exist
an $SQ^p(X)$-space $Y'$ and an isomorphism $S'\colon Y'\to X'$ such that 
$\norm{S'^{-1} T_k'S'}\leq 1$ for every $k=1,\ldots,d$. 
On the other hand, it follows from Lemma \ref{6Rota} 
that there exist
an $SQ^p(X)$-space $Y''$ and an isomorphism $S''\colon Y''\to X''$ such that 
$\norm{S''^{-1} T_k''S''}\leq 1$ for every 
$k=1,\ldots,d$.
Now it suffices to define
$$
Y=Y'\overset{p}\otimes Y''
\qquad\hbox{and}\qquad S=S'\oplus 
S''\colon Y\longrightarrow X
$$
to obtain the claimed similarity property.
\end{proof}

\begin{corollary}\label{Hilbert}
Let $H$ be a Hilbert space, let $d\geq 1$ be an integer and let
$(T_1,\dots,T_d)$ be a commuting family of power bounded on $H$
such that each $T_k$ is either a compact or a Rota operator. Then there exists
an invertible $S\in B(H)$ such that 
 $\norm{S^{-1}T_kS}\leq 1$ for all $k=1,\ldots,d$.
\end{corollary}

\begin{proof}
Apply part (2) of Theorem \ref{Full-Main} with $X=H$ and $p=2$.
Then the space $Y$ obtained there
is a Hilbert space. The existence of an isomorphism $S\colon Y\to H$
implies the existence of a unitary $U\colon H\to Y$. Then $SU\in B(H)$ is invertible and 
$(SU)^{-1}T_k(SU)$ is  a contraction 
for all $k=1,\ldots,d$.
\end{proof}

\bigskip
\noindent
{\bf Acknowledgements.} 
This work 
has been supported by the EIPHI Graduate school (contract ANR-17-EURE-0002).

\bigskip
\end{document}